 \documentclass[12pt, a4paper]{elsarticle}
\usepackage{amsmath}   
\usepackage{comment}
\usepackage{amsfonts}
\usepackage{amssymb}   
\usepackage{epsfig}
\usepackage{graphicx}
\usepackage{amsthm}
\usepackage{newlfont}
\usepackage{eucal}
\usepackage{caption}
\usepackage{epstopdf}
\usepackage{color}
\usepackage{tikz}


\newtheorem{thm}{Theorem}[section]
\newtheorem{lem}[thm]{Lemma}
\newtheorem{cor}[thm]{Corollary}
\newtheorem{pro}[thm]{Proposition}

\newtheorem{con}[thm]{Conjecture}

\newtheorem{problem}[thm]{Problem}
\theoremstyle{definition}
\newtheorem{den}[thm]{Definition}
\theoremstyle{remark}
\newtheorem{rem}[thm]{Remark}
\newtheorem{claim}[]{Claim}

\renewcommand{\labelenumi}{(\roman{enumi})}
\graphicspath{{figures/}}
\begin{document}
\begin{frontmatter}


%% use the fnref command within \author or \affiliation for %footnotes;
\title{The middle-level graphs are the only finite regular partial cubes with girth 6\tnoteref{t1}}
\tnotetext[t1]{This work was partially supported by the National Natural Science Foundation of China (No. 12671410).}

\author{Zhaoman Huang}\ead{zhaomanhuang@163.com}
\author{Yan-Ting Xie}\ead{1976916367@qq.com}
\author{Shou-Jun Xu \corref{mycorrespondingauthor}}
\cortext[mycorrespondingauthor]{Corresponding author}
\ead{shjxu@lzu.edu.cn}
\address{School of Mathematics and Statistics, Gansu Center for Applied Mathematics, Lanzhou University, Lanzhou, Gansu 730000, China}

\begin{abstract}
Partial cubes are graphs that admit an isometric embedding into a hypercube, and their convex cycle structure plays a crucial role in characterizing their properties. Marc conjectured (T. Marc, J. Graph Theory 86 (2017), 406--421) that the middle-level graphs are the only finite vertex-transitive partial cubes with girth \(6\). In this paper, by proving that all convex cycles of finite regular partial cubes with girth \(6\) are \(6\)-cycles, we establish a stronger regularity result: the middle-level graphs are the only finite regular partial cubes with girth \(6\).

%This builds on the known characterization that a finite \(k\)-regular partial cube all of whose convex cycles are \(6\)-cycles is isomorphic to a doubled odd graph, and extends it by showing that every convex cycle in a finite regular partial cube of girth \(6\) has length \(6\). Since doubled odd graphs are vertex-transitive, this classification settles Marc's conjecture and extends the case of girth \(6\) in his classification of cubic vertex-transitive partial cubes. It complements the existing result of Marc (T. Marc, European J. Combin. 55 (2016), 62--72) that there are no finite partial cubes of girth greater than \(6\) and minimum degree at least \(3\), and thus contributes to the classification of all finite \(k\)-regular partial cubes.
\end{abstract}


\end{frontmatter}


\section{Introduction}

Hypercubes are fundamental, widely known mathematical objects, whose attractiveness comes from their high dimensional, sometimes non-intuitive properties. Formally, a \emph{hypercube of dimension \(n\)} (or \emph{\(n\)-cube} for short), denoted by \(Q_n\), is the graph whose vertex set consists of the \(0\)-\(1\) sequences \((a_1,a_2,\ldots,a_n)\) with \(a_i\in\{0,1\}\) for \(i=1,\ldots,n\), where two vertices are adjacent precisely when the corresponding sequences differ in exactly one coordinate. Among the substructures of hypercubes, isometric subgraphs are particularly important: they preserve distances in the hypercube, and as a class they contain many graph families that arise independently in discrete geometry, combinatorics, and geometric group theory \cite{chepoi2016,philibert2021}. This motivates the study of isometric subgraphs of hypercubes, which are called \emph{partial cubes} \cite{gp71}. More concretely, partial cubes capture the complexity of vector arrangements in Euclidean space and have intimate connections with linear algebra and geometry \cite{marc18}. These graphs inherit rich structural properties from \(Q_n\), including bipartiteness, and have found numerous applications in various fields \cite{b2006,bfsr1995,e2009,efo2008,ks12,kn2015}. For classical results and systematic summaries, we refer to \cite{hik11,ik00,o08}.

%\emph{Regular graphs} are graphs that each of its vertices has the same degree. Many important graph classes are subclasses of regular graphs, such that vertex-transitive graphs, distance regular graphs, and so forth. Moreover, many models for interconnection networks can be understood as regular graphs, like, hypercubes. Since partial cubes are graphs inheriting metric properties from hypercubes, finding the regular partial cubes is an interesting problem. Early studies by Mulder \cite{mu80} revealed that hypercubes are the only regular median graphs, a key subclass of partial cubes. For the general case, Klav\v{z}ar and Shpectorov \cite{ks07} showed that the variety of regular partial cubes, even the variety of cubic ones, is too big to allow an explicit classification, so it is necessary to find the regular partial cubes under some given conditions.

\begin{figure}[htbp]
  \centering
  \includegraphics[width=.25\linewidth]{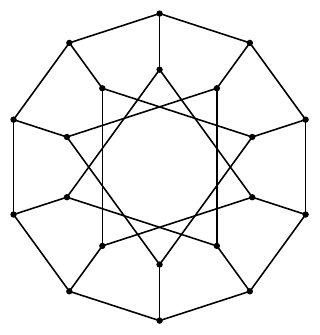}
  \caption{The Desargues graph $G(10,3)$, which is isomorphic to $M_5$.}
  \label{fig:desargues}
\end{figure}

The middle-level graphs need to be defined first. For a positive integer \(n\), the middle-level graph \(M_{2n+1}\) is the subgraph of \(Q_{2n+1}\) induced by the vertices \((a_1,a_2,\ldots,a_{2n+1})\) having exactly \(n\) or \(n+1\) coordinates equal to \(1\). In particular, \(M_3\cong C_6\), and \(M_5\) is isomorphic to the Desargues graph \(G(10,3)\) (see Fig.~\ref{fig:desargues}) \cite{mar171}. These graphs are also known as doubled odd graphs \cite{bcn89,ko92,xfx24}. For every positive integer \(n\), \(M_{2n+1}\) is a finite \((n+1)\)-regular vertex-transitive partial cube of girth \(6\) \cite{we92,xfx24}.

Median graphs form an extensively studied subclass of partial cubes, and their structural characterizations provide a natural starting point for investigating analogous problems in the broader class of partial cubes. In particular, Mulder~\cite{mu80} proved that the finite regular median graphs are precisely the hypercubes. This characterization naturally raises the question of classifying finite regular partial cubes. In the cubic case, Klav\v{z}ar and Lipovec~\cite{kl03} considered the problem and proved that among the generalized Petersen graphs, only the even prisms $K_2\square C_{2n}$ with $n\geq2$ and the Desargues graph $G(10,3)$ are partial cubes, where \(\square\) denotes the Cartesian product. For cubic partial cubes of small order, Bonnington et al.~\cite{bkl03} gave a complete list with at most \(30\) vertices, and they used expansions to construct examples of larger order. Subsequently, Bre\v{s}ar et al.~\cite{bklm04} introduced cubic inflation and used it to obtain 5 new Cartesian prime cubic partial cubes. Eppstein~\cite{epp06} used simplicial arrangements of lines and pseudolines to construct 9 new infinite families of cubic partial cubes and many sporadic examples. In a further development, Klav\v{z}ar and Shpectorov~\cite{ks07} introduced the notion of a tribe and used it to obtain 21 new cubic partial cubes. Taken together, these results illustrate the considerable structural diversity of partial cubes even in the cubic case and motivate the study of finite regular partial cubes under additional structural conditions.

Two natural additional conditions are vertex transitivity and distance regularity, both of which imply regularity. Among finite distance-regular partial cubes that contain a cycle, Weichsel~\cite{we92} classified those of girth $4$ as $Q_n$ with $n\geq2$, those of girth \(6\) as the middle-level graphs \(M_{2k+1}\) with \(k\geq1\), and those of girth greater than $6$ as the even cycles of length at least $8$. In the setting of Cayley graphs, which are vertex-transitive, Xie et al.~\cite{xfx22} showed that a connected Cayley graph of the symmetric group \(\mathfrak S_n\) generated by transpositions is a partial cube if and only if it is isomorphic to the bubble sort graph $BS_n$. They also obtained the same three graph families as Weichsel in their characterization of finite regular $2$-arc-transitive partial cubes other than $K_1$ and $K_2$~\cite{xfx23}. In both characterizations, the graphs of girth $6$ are precisely $M_{2k+1}$ for positive integer $k$.

Another natural restriction on regular partial cubes is their girth, which is closely related to the structure of convex cycles. The convex hull of every isometric cycle in a median graph is a hypercube~\cite{polat07}. Since $Q_2$ is the only hypercube that is a cycle, every convex cycle in a median graph has length $4$. Every shortest cycle in a partial cube is convex~\cite{xfx23}, so every median graph containing a cycle has girth $4$. In contrast, each even cycle $C_{2n}$ with $n\geq3$ is a partial cube whose unique cycle is convex. By analyzing intersections of isometric cycles, Marc~\cite{mar16} showed that the finite regular partial cubes of girth at least~$8$ are precisely $K_1$, $K_2$, and the even cycles $C_{2n}$ with $n\geq4$. In particular, a finite regular partial cube of degree at least three has girth \(4\) or \(6\). In his subsequent classification of finite cubic vertex-transitive partial cubes, Marc~\cite{mar171} showed that $G(10,3)\cong M_{5}$ is the only one of girth $6$. Marc~\cite[Conjecture~1]{mar171} proposed the following conjecture.

\begin{con}{\em\cite[Conjecture~1]{mar171}}\label{C1.1}
The middle-level graphs are the only finite vertex-transitive partial cubes of girth $6$.
\end{con}

Convex cycles play a crucial role in the structural study of partial cubes. Every finite partial cube admits a convex cycle basis~\cite{hls13}, and Klav\v{z}ar and Shpectorov~\cite{ks12} introduced the convex excess of a graph in terms of the lengths of its convex cycles. Xie, Feng, and Xu~\cite{xfx24} characterized finite regular partial cubes that contain a cycle and in which all convex cycles have the same length. The corresponding graphs are the hypercubes \(Q_n\) with \(n\geq2\) when the common length is \(4\), the middle-level graphs \(M_{2k+1}\) with \(k\geq1\) when it is \(6\), and the cycle \(C_{2r}\) when it is \(2r\geq8\). They also proved that the finite regular almost-median graphs are exactly the hypercubes~\cite{xfx24}, extending Mulder's characterization of finite regular median graphs~\cite{mu80}. Of particular relevance to Conjecture~\ref{C1.1} is the following characterization of finite regular partial cubes of girth $6$.

\begin{thm}{\em\cite{xfx24}}\label{thm1.2}
Let $G$ be a finite $k$-regular partial cube of girth $6$, where $k\geq2$. The following statements are equivalent.
\begin{enumerate}
\renewcommand{\labelenumi}{(\alph{enumi})}
\item Every convex cycle in $G$ has length $6$;
\item Every path with length $3$ in $G$ lies on a cycle with length 6 in \(G\);
\item $G\cong M_{2k-1}$.
\end{enumerate}
\end{thm}

In light of this characterization, Xie et al.~\cite{xfx24} asked whether condition (a), or equivalently condition (b), holds for every finite vertex-transitive partial cube of girth $6$. By Theorem~\ref{thm1.2}, this question is equivalent to Conjecture~\ref{C1.1}, since every finite vertex-transitive graph is regular. In this paper, we prove the stronger statement that every convex cycle in a finite regular partial cube of girth $6$ has length $6$. Combining this with Theorem~\ref{thm1.2}, we obtain our main result.

\begin{thm}\label{thm1.3}
The middle-level graphs are the only finite regular partial cubes of girth $6$.
\end{thm}

Every vertex-transitive graph is regular, and $M_{2k+1}$ with $k\ge1$ is vertex-transitive. Therefore, Theorem~\ref{thm1.3} confirms Conjecture~\ref{C1.1}.

\begin{thm}\label{cor1.4}
The middle-level graphs are the only finite vertex-transitive partial cubes of girth $6$.
\end{thm}

%It also complements the existing results in \cite{mar16}, no finite partial cubes with girth more than 6 and minimum degree at least 3; and contributes to the classification of all $k$-regular finite partial cubes.

Section~2 introduces the necessary terminology and recalls basic properties of partial cubes. Section~3 contains the proof of our main theorem. Section 4 summarizes the paper and poses the characterization problem for finite Cartesian prime cubic partial cubes of girth \(4\)

\section{Preliminaries}
Throughout the paper, graphs are finite, simple, undirected, and connected. We denote the vertex set and edge set of a graph $G$ by $V(G)$ and $E(G)$, respectively. The \emph{degree} of a vertex is its number of neighbors. A graph is \emph{$k$-regular} if every vertex has degree $k$. A \emph{walk} in $G$ is a sequence $v_0v_1\cdots v_\ell$ of vertices of $G$ such that $v_iv_{i+1}\in E(G)$ for every $0\le i<\ell$. Its \emph{length} is $\ell$, the number of edge traversals. A \emph{path} is a walk in which all vertices are distinct, and a \emph{cycle} is a closed walk of length at least \(3\) in which all vertices are distinct except that the initial and terminal vertices coincide. A path (resp., a cycle) of length \(\ell\) is called an \emph{\(\ell\)-path} (resp., an \emph{\(\ell\)-cycle}). For $u,v\in V(G)$, a shortest path from $u$ to $v$ in $G$ is called a $u,v$-\emph{geodesic}, and its length is the \emph{distance} $d_G(u,v)$ between \(u\) and \(v\) in \(G\). We write $d(u,v)$ when the graph is clear from the context. The \emph{diameter} of $G$ is the maximum of $d(u,v)$ over all $u,v\in V(G)$. The length of a shortest cycle in \(G\) is called the \emph{girth} of \(G\), denoted by \(g(G)\). If \(G\) is acyclic, we set \(g(G)=\infty\).

Let \(P=v_0v_1\cdots v_n\) be a path and \(C=u_0u_1\cdots u_mu_0\) a cycle of \(G\). Denote by \(v_iPv_j\) for \(0\le i\le j\le n\) the \emph{subpath} \(v_iv_{i+1}\cdots v_j\) of \(P\). For \(u_i,u_j\in V(C)\), with indices taken modulo \(m+1\), denote by \(u_iu_{i+1}Cu_j\) (resp., \(u_iu_{i-1}Cu_j\)) the \emph{subpath} \(u_iu_{i+1}\cdots u_j\) (resp., \(u_iu_{i-1}\cdots u_j\)) of \(C\) in the forward (resp., reverse) direction. If \(m=2h-1\), then for each \(i\), the vertices \(u_i\) and \(u_{i+h}\) are \emph{antipodal vertices} of \(C\), and the edges \(u_iu_{i+1}\) and \(u_{i+h}u_{i+h+1}\) are \emph{antipodal edges} of \(C\). A \emph{half} of an even cycle is either of the two paths \(u_iu_{i+1}Cu_{i+h}\) and \(u_iu_{i-1}Cu_{i+h}\) joining any pair of its antipodal vertices \(u_i\) and \(u_{i+h}\). If the last vertex of a walk \(P\) is the first vertex of a walk \(Q\), we write \(PQ\) for their \emph{concatenation}, counting the common vertex only once. We regard an edge as a walk of length \(1\) in the indicated direction. We use the same notation for several consecutive walks. The concatenation is a path whenever its vertices are distinct.

A subgraph $H$ of $G$ is \emph{isometric} if $d_H(u,v)=d_G(u,v)$ for all $u,v\in V(H)$. It is \emph{convex} if it contains every geodesic in $G$ between any two of its vertices. Every convex subgraph is isometric, and every isometric subgraph is induced.

The \emph{Djokovi\'c--Winkler relation} $\Theta$ \cite{dj73,w84} on edges of $G$ is defined by $uv\,\Theta\,xy$ if 
\[
d(u,x)+d(v,y)\ne d(u,y)+d(v,x).
\]
If \(G\) is bipartite and \(e=uv\) and \(f=xy\) are edges of \(G\), then \(e\,\Theta\,f~\Longleftrightarrow~ d(u,x)=d(v,y)\) and \(d(u,y)=d(v,x).\) Winkler~\cite{w84} proved that a connected graph \(G\) is a partial cube if and only if \(G\) is bipartite and \(\Theta\) is an equivalence relation on \(E(G)\).

Let \(G\) be a partial cube. The equivalence classes of \(\Theta\) are called \emph{\(\Theta\)-classes}. For \(e=uv\in E(G)\), denote the \(\Theta\)-class containing \(e\) by \(F_{uv}\) or \(F_e\), so that \(F_{uv}=\{f\in E(G)\mid f\,\Theta\,uv\}\). Let \(W_{uv}=\{w\in V(G)\mid d(u,w)<d(v,w)\},\) and let \(U_{uv}\) consist of the vertices of \(W_{uv}\) incident with an edge in \(F_{uv}\). Define \(W_{vu}\) and \(U_{vu}\) by interchanging \(u\) and \(v\). The sets \(W_{uv}\) and \(W_{vu}\) are the two \emph{semicubes} of \(F_{uv}\). The subgraphs induced by \(W_{uv}\) and \(W_{vu}\) are convex, and $F_{uv}$ consists of exactly the edges joining them. In an isometric hypercube embedding, they are the two levels of the coordinate corresponding to $F_{uv}$.

The following simple propositions about partial cubes will be useful:

\begin{pro}{\em\cite{hik11}}\label{P2.2}
Let $G$ be a partial cube and $e\in E(G)$, $P$ a walk connecting the two endpoints of $e$ and containing no $e$. Then there exists an edge $f$ on $P$ satisfying $e\,\Theta\, f$.
\end{pro}

\begin{pro}{\em\cite{mas09}}\label{P2.3}
Let $G$ be a partial cube and $C$ an isometric cycle in it. Then each pair of antipodal edges of $C$ are in relation $\Theta$.
\end{pro}

\begin{pro}{\em\cite{ik00}}\label{P2.4}
Let $G$ be a partial cube with a path $P$ in it. $P$ in $G$ is a geodesic if and only if no two distinct edges on it are in relation $\Theta$. In particular, two adjacent edges in a partial cube can not be in relation $\Theta$.
\end{pro}

\begin{pro}{\em\cite{xfx23}}\label{P2.5}
Let \(G\) be a partial cube and \(C\) its shortest cycle in \(G\). Then \(C\) is convex.
\end{pro}

The following proposition follows from Propositions~\ref{P2.2} and~\ref{P2.4}.

\begin{pro}{\em\cite{xfx23}}\label{P2.6}
Let $G$ be a partial cube, $u,v$ two vertices in $G$ where $d(u,v)\geqslant 2$ and $P_1$, $P_2$ two $u,v$-geodesics. Then, for each edge $e$ on $P_1$, there exists exactly one edge $e'$ on $P_2$ satisfying that $e'\,\Theta\, e$.
\end{pro}

Let \(H\) be an induced subgraph of \(G\). Denote \(\partial H=\{uv\in E(G)\mid u\in V(H),\ v\notin V(H)\}.\) About the convex subgraph of a bipartite graph, Imrich and Klav\v{z}ar \cite{ik98} obtained the following lemma, which is called the \emph{Convexity Lemma}.

\begin{lem}{\em\cite{ik98}}\label{P2.7}
An induced connected subgraph $H$ of a bipartite graph $G$ is convex if and only if no edge of $\partial\, H$ is in relation $\Theta$ to an edge in $H$.
\end{lem}

To describe the structure between edges in the same $\Theta$-class, we recall the notion of a traverse introduced by Marc~\cite{mar16}.

\begin{den}[\cite{mar16}]\label{D2.8}
Let $v_1u_1\,\Theta\,v_2u_2$ in a partial cube $G$, with $v_2\in U_{v_1u_1}$. Let $C_1,\ldots,C_n$, where $n\geq 1$, be a sequence of isometric cycles such that $v_1u_1$ lies only on $C_1$, $v_2u_2$ lies only on $C_n$ and each pair $C_i$ and $C_{i+1}$, for $1\le i< n$, intersects in exactly one edge and this edge is in $F_{v_1u_1}$, all other pairs do not intersect. If the shortest path from $v_1$ to $v_2$ on the union of $C_1,\ldots,C_n$ is a shortest $v_{1},v_{2}$-path in $G$, we call the sequence of cycles $T:=(C_1,\ldots,C_n)$ the \emph{traverse} from $v_1u_1$ to $v_2u_2$. We call the shortest $v_1,v_2$-path (resp., $u_{1},u_{2}$-path) on the union of $C_1,\ldots,C_n$ the \emph{$v_1,v_2$-side} (resp., $u_{1},u_{2}$-side) of the traverse. If all cycles on a traverse are convex, we call the traverse a \emph{convex traverse}.
\end{den}

\begin{lem}[{\cite{mar16}}]\label{L2.9}
For any pair of distinct edges \(v_1u_1\) and \(v_2u_2\) in a partial cube \(G\) with \(v_1u_1\,\Theta\,v_2u_2\), there exists a convex traverse from \(v_1u_1\) to \(v_2u_2\).
\end{lem}

%A \emph{half} of an even cycle $C$ is either of the two paths on $C$ joining a pair of antipodal vertices.

\begin{lem}[{\cite{mar16}}]\label{L2.10}
Let \(P=v_0v_1v_2\cdots v_m\) be a geodesic in a partial cube. If there is some other shortest \(v_0,v_m\)-path, then there exists a convex cycle \(C\) of the form \(C=v_iw_{i+1}w_{i+2}\cdots w_{j-1}v_j\\v_{j-1}\cdots v_{i+1}v_i\) for some \(0\le i<j-1\le m-1\) and \(j-i-1\) vertices \(w_{i+1},w_{i+2},\ldots,w_{j-1}\) not on \(P\).
\end{lem}

The following lemma is a corollary of Lemma \ref{L2.10}.

\begin{lem}[{\cite{mar16}}]\label{L2.11}
Let \(v_0u_0\) and \(v_mu_m\) be distinct edges of a partial cube \(G\) such that \(v_0u_0\,\Theta\,v_mu_m\). If \(P=v_0v_1v_2\cdots v_m\) is a geodesic, then either \(P\) is the \(v_0,v_m\)-side of a convex traverse from \(v_0u_0\) to \(v_mu_m\), or there exists a convex cycle \(C\) of the form \(C=v_iw_{i+1}w_{i+2}\cdots w_{j-1}v_j\) \(v_{j-1}\cdots v_{i+1}v_i\) for some \(0\le i<j-1\le m-1\) and \(j-i-1\) vertices \(w_{i+1},w_{i+2},\ldots,w_{j-1}\) not on \(P\).
\end{lem}

The vertices \(v_i\) and \(v_j\) are a pair of antipodal vertices of \(C=v_iw_{i+1}w_{i+2}\cdots w_{j-1}v_jv_{j-1}\cdots \\v_{i+1}v_i\) in Lemma \ref{L2.11}.

\begin{rem}\label{re2.11}
Let \(C=v_iv_{i+1}\cdots v_{i+2h-1}v_i\) be an isometric cycle of length \(2h\). For \(i\le j<i+2h\), let \(e_j=v_jv_{j+1}\), with all subscripts taken modulo \(2h\). By Propositions~\ref{P2.3} and~\ref{P2.4}, we have \(e_j\,\Theta\,e_{j+h}\) for every such \(j\). Thus, when the two halves \(v_iv_{i+1}Cv_{i+h}\) and \(v_iv_{i+2h-1}Cv_{i+h}\) are read from \(v_i\) to \(v_{i+h}\), their sequences of \(\Theta\)-classes are reverses of one another.

Let \(T:=(C_1,\ldots,C_n)\) be a traverse in class \(F\) from \(e_0=uv\) to \(e_n=xy\), where \(x\in W_{uv}\) and \(y\in W_{vu}\). For \(1\le i<n\), let \(e_i\) be the edge in \(F\) shared by \(C_i\) and \(C_{i+1}\). For each \(1\le i\le n\), the two edges of \(C_i\) in \(F\) are the antipodal edges \(e_{i-1}\) and \(e_i\). If \(|C_i|=2h_i\), deleting these two edges from \(C_i\) leaves two paths of length \(h_i-1\), one in \(W_{uv}\) and the other in \(W_{vu}\). Read both paths from their endpoints on $e_{i-1}$ to their endpoints on $e_i$. Since antipodal edges of $C_i$ belong to the same $\Theta$-class, the two sequences of $\Theta$-classes are reverses of one another.
\end{rem}

We next consider isometric cycles that share at least two incident edges and introduce a particular type of intersection between them.

\begin{den}[\cite{mar16}]\label{D2.12}
Let \(C_1=v_0v_1\cdots v_{2m+2n_1-1}v_0\) and \(C_2=u_0u_1\cdots u_{2m+2n_2-1}u_0\) be isometric cycles with \(u_0=v_0,\ldots,u_m=v_m\) for \(m\ge 2\), and all the other vertices pairwise different. Then we say that \(C_1\) and \(C_2\) \emph{intertwine} and define $i(C_1,C_2)=n_1+n_2\ge0$ as the \emph{residue of intertwining}.
\end{den}

Notice that the residue of intertwining can be calculated as
\[
i(C_1,C_2)=\frac{l_1+l_2-4m}{2},
\]
where \(l_1\) and \(l_2\) are the lengths of \(C_1\) and \(C_2\), respectively, and \(m\) is the number of edges in their intersection. Also note that, in a partial cube, \(m\le \min\{\frac{l_1}{2}, \frac{l_2}{2}\}\).

\begin{pro}[{\cite{mar171}}]\label{P2.13}
If two distinct convex cycles of a partial cube share more than an edge or a vertex, then they intertwine.
\end{pro}

We also record a consequence of convexity for antipodal vertices of an even cycle.

\begin{lem}[{\cite{hls13}}]\label{lem2.14}
Let $C$ be a convex even cycle in a graph $G$, and let $x$ and $y$ be antipodal vertices on $C$. Then the two $x,y$-paths in $C$ are precisely the $x,y$-geodesics in $G$. In particular, every convex subgraph of $G$ that contains $x$ and $y$ also contains $C$.
\end{lem}

\section{Proof of Theorem~\ref{thm1.3}}

In this section, we aim to prove our main result: the middle-level graphs are the only finite regular partial cubes with girth 6. We first prove that in a partial cube \(G\) of girth \(6\), any two distinct convex cycles that share two incident edges both have length \(6\). If \(G\) is also regular, we show that every path of length three in \(G\) lies in a unique convex cycle of \(G\) and consequently deduce that all convex cycles in \(G\) have length \(6\).

Throughout this section, each edge is labeled by its \(\Theta\)-class. Let \(S(x,y)\) denote the set of \(\Theta\)-classes whose semicubes separate \(x\) and \(y\), and let \(\mathcal L(G)\) denote the set of labels on a graph \(G\). An isometric hypercube embedding yields
\[
d(x,y)=|S(x,y)|
~\text{and}~
S(x,z)=S(x,y)\mathbin{\triangle}S(y,z),
\]
where \(\triangle\) denotes symmetric difference. The labels of an \(x,y\)-geodesic are exactly the members of \(S(x,y)\), with each label appearing exactly once. %Since a walk with distinct labels changes exactly as many coordinates as its length, it is a geodesic.

If \(x\) has a neighbor \(x'\) such that the edge \(xx'\) belongs to the \(\Theta\)-class \(F\), we denote \(x'\) by \(x_F\). Such a neighbor is unique by Proposition~\ref{P2.4}. We have
\[
S(x_F,y)=S(x,y)\mathbin{\triangle}\{F\}
~\text{and}~
S(x_F,y_F)=S(x,y),
\]
whenever the indicated neighbors exist. If \(xy\in E(G)\setminus F\) and both \(x_F\) and \(y_F\) exist, then \(S(x_F,y_F)=S(x,y)\) implies \(x_Fy_F\in E(G)\). Hence, \(xyy_Fx_Fx\) is a \(4\)-cycle.

\begin{lem}\label{boundary}
Let \(C\) be a convex cycle in a partial cube \(G\) with \(g(G)\ge6\), and let \(F\) be a \(\Theta\)-class of \(G\). For distinct vertices \(a,b\in V(C)\), if the vertices $a_F,b_F$ exist and the edges \(aa_F,bb_F\) both lie in \(\partial C\), then there is a unique \(a_F,b_F\)-geodesic in \(G\).
\end{lem}

\begin{proof}
By Lemma~\ref{P2.7}, $F\notin\mathcal L(C)$, so $C$ lies in one semicube of $F$. By Lemma~\ref{L2.9}, choose a convex traverse $T:=(C_1,\ldots,C_n)$ from $aa_F$ to $bb_F$. Let $Q$ and $P=u_0(=a_F)u_1\cdots u_m(=b_F)$ be its $a,b$-side and $a_F,b_F$-side, respectively. Both sides are geodesics, and the convexity of $C$ ensures that $Q$ lies on $C$. Since $S(a_F,b_F)=S(a,b)$, every label of $P$ occurs on $Q$ and hence on $C$. For $1\leq t\leq n$, let $Q_t$ and $P_t$ be the subpaths of $C_t$ on $Q$ and $P$, respectively. By Remark~\ref{re2.11}, $P_t$ has length $|E(C_t)|/2-1\geq2$, and its set of labels is $\mathcal L(C_t)\setminus\{F\}$. Thus, $\mathcal L(C_t)\subseteq\mathcal L(C)\cup\{F\}$.

Suppose to the contrary that there is another \(a_F,b_F\)-geodesic. By Lemma~\ref{L2.10}, there is a convex cycle \(C'=u_iw_{i+1}\cdots w_{j-1}u_ju_{j-1}\cdots u_{i+1}u_i\) for some \(0\le i<j-1\le m-1\) and vertices \(w_{i+1},\ldots,w_{j-1}\) outside \(P\). Let \(P'=u_iu_{i+1}\cdots u_j\). Since \(P'\) is a half of \(C'\), it contains every label of \(C'\) by Proposition~\ref{P2.6}. Thus, \(\mathcal L(C')\subseteq\mathcal L(C)\). The hypothesis \(g(G)\ge6\) gives \(|E(C')|\ge 6\), hence \(|E(P')|\ge 3\). Since each \(P_t\) has at least two edges, any three consecutive edges of \(P'\) belong to at most two of the subpaths \(P_1,\ldots,P_n\). %In fact, to use edges from three subpaths, they would have to contain the entire middle subpath and at least one edge from each of the other two. This would force the middle subpath to consist of a single edge, so the convex cycle containing that subpath would be a $4$-cycle, contradicting $g(G)=6$. 
Thus, for some \(t\) and \(i\le k\le j-2\), the two edges \(u_ku_{k+1}\) and \(u_{k+1}u_{k+2}\) of \(P'\) both lie on \(P_t\). Denote their labels by \(A\) and \(B\), respectively. $A,B\in\mathcal{L}(C)$ while $F\not\in \mathcal{L}(C)$, so $A,B\neq F$. Let \(v\) and \(z\) be the vertices antipodal to \(u_{k+1}\) on \(C_t\) and \(C'\), respectively. A half of \(C_t\) from \(u_{k+1}\) to \(v\) uses \(F\) exactly once, so \(v\) lies on \(Q_t\). By Proposition~\ref{P2.3}, the two edges of \(C_t\) incident with \(v\) have labels \(A\) and \(B\). 

The halves of $C_t$ and $C'$ joining \(u_{k+1}\) to \(v\) and to \(z\), respectively, give \(S(u_{k+1},v)=\mathcal L(C_t)\) and \(S(u_{k+1},z)=\mathcal L(C')\). Since \(A\) and \(B\) occur in both cycles, we obtain
\[
S(v,z)=\mathcal L(C_t)\mathbin{\triangle}\mathcal L(C')
\subseteq \bigl(\mathcal L(C)\setminus\{A,B\}\bigr)\cup\{F\}.
\]
Moreover, \(F\in\mathcal L(C_t)\setminus\mathcal L(C')\), so \(F\in S(v,z)\) and \(v\ne z\). Let \(e\) be the first edge of a \(v,z\)-geodesic. Its label belongs to \(S(v,z)\). If the label lies in \(\mathcal L(C)\setminus\{A,B\}\), then \(e\in\partial C\), since the two edges of \(C\) incident with \(v\) have labels \(A\) and \(B\). If the label is \(F\), then \(e\in\partial C_t\), since \(v\) is internal to \(Q_t\) and the two edges of \(C_t\) incident with \(v\) also have labels \(A\) and \(B\). In either case, we obtain a contradiction to Lemma~\ref{P2.7}.
\end{proof}

\begin{lem}\label{L3.1}
Let \(G\) be a partial cube with \(g(G)=6\), and let \(C\) be a convex cycle in \(G\). If there is a \(6\)-cycle \(C'\) intertwining with \(C\), then \(C\) is a \(6\)-cycle.
\end{lem}

\begin{proof}
Suppose to the contrary that \(C=v_0v_1\cdots v_{2d-1}v_0\), where \(d\geq4\). The \(6\)-cycle \(C'\) is convex by Proposition~\ref{P2.5}. If \(C\) and \(C'\) share at least four vertices, then \(C\) contains a pair of antipodal vertices of \(C'\). By Lemma~\ref{lem2.14} and the convexity of \(C\), we have \(C'\subseteq C\), and hence \(C=C'\), a contradiction. Since \(C\) and \(C'\) intertwine, their intersection is a path of length at least two. As they share at most three vertices, their intersection is a \(2\)-path. Without loss of generality, assume that this path is \(v_0v_1v_2\). We may then write \(C'=v_0v_1v_2ytxv_0\), where \(x,t,y\notin V(C)\).

For \(1\le i\le d\), let \(A_i\) denote the label of the edge \(v_{i-1}v_i\). These labels are distinct by Proposition~\ref{P2.4} and occur in the same order along \(v_dv_{d+1}Cv_0\) by Proposition~\ref{P2.3}. Applied to \(C'\), the latter proposition shows that \(v_0x\) and \(v_2y\) have a common label, denoted by \(F\), and that \(xt\) and \(yt\) have labels \(A_2\) and \(A_1\), respectively. Since \(v_0x\in\partial C\), Lemma~\ref{P2.7} gives \(F\notin\mathcal L(C)\). Let \(z=v_{d+1}\). We have \(S(v_0,z)=\{A_2,A_3,\ldots,A_d\}\) and \(S(v_0,t)=\{A_2,F\}\), so \(S(z,t)=\{F,A_3,A_4,\ldots,A_d\}\). Since the two edges of \(C\) incident with \(z\) have labels \(A_1\) and \(A_2\), an edge incident with \(z\) whose label belongs to \(\{A_3,\ldots,A_d\}\) would lie in \(\partial C\) and have a label used on \(C\), contrary to Lemma~\ref{P2.7}. Therefore, every \(z,t\)-geodesic starts with an edge labeled \(F\), so \(z_F\) exists. Since $C$ is induced and $F\notin\mathcal L(C)$, the edge $zz_F$ lies in $\partial C$. Since \(S(t,z_F)=S(t,z)\mathbin{\triangle}\{F\} =\{A_3,\ldots,A_d\}\), a \(t,z_F\)-geodesic has length \(d-2\). Let \(P\) be such a geodesic. Since \(x=(v_0)_F\) and \(y=(v_2)_F\), we have
\[
d(x,z_F)=d(v_0,z)=d-1
\]
and 
\[
d(y,z_F)=d(v_2,z)=d-1.
\]
Both paths \(xtPz_F\) and \(ytPz_F\) have length \(d-1\), so they are geodesics. By Lemma~\ref{boundary}, \(xtPz_F\) and \(ytPz_F\) are the unique geodesics from \(x\) to \(z_F\) and from \(y\) to \(z_F\), respectively. By Lemma~\ref{L2.9}, choose convex traverses $T_1$ from $v_0x$ to $zz_F$ and $T_2$ from $v_2y$ to $zz_F$. By the convexity of \(C\), the \(v_0,z\)-side of \(T_1\) and the \(v_2,z\)-side of \(T_2\) are the paths \(v_0v_{2d-1}C v_{d+1}(=z)\) and \(v_2v_3Cv_{d+1}(=z)\), respectively. Read toward \(z\), these paths have label sequences \(A_d,A_{d-1},\ldots,A_2\) and \(A_3,A_4,\ldots,A_d,A_1\), respectively. By the uniqueness just proved in Lemma \ref{boundary}, the \(x,z_{F}\)-side and  \(y,z_{F}\)-side are $xtPz_F$ and $ytPz_F$, respectively.

\begin{figure}[htbp]
  \centering
  \includegraphics[width=0.5\linewidth]{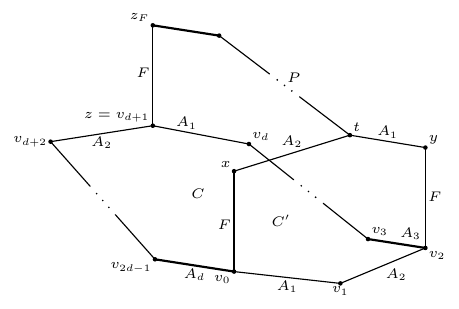}
  \caption{Illustration of the proof of Lemma~\ref{L3.1}.}
  \label{fig:lemma31}
\end{figure}

We claim that \(T_1\) consists of a single convex cycle. As mentioned above, the \(v_0,z\)-side of \(T_1\) is \(P_1:=v_0v_{2d-1}C v_{d+1}(=z)\) and the \(x,z_{F}\)-side is $xtPz_F$. Suppose to the contrary that \(T_1:=(C_1,\ldots,C_m)\) for some \(m\geq2\).   %Let \(P_1\) be the \(v_0,z\)-side of \(T_1\), and 
Let \(z'z_F'\) be the common edge of \(C_1\) and \(C_2\), with \(z'\in V(P_1)\) and $z'\neq z$. The subpath of the \(x,z_F\)-side in \(C_1\) starts with \(xt\), which has label \(A_2\). By Remark~\ref{re2.11}, the subpath \(v_0P_1z'\) of \(P_1\) therefore ends with an edge of label \(A_2\). Since the edge $v_{d+2}z$ is assigned the label $A_2$, the label $A_2$ appears on two distinct edges of the geodesic $P_1$, contradicting Proposition  \ref{P2.4}. Thus,  \(T_1\) consists of a single convex cycle. Similarly,  \(T_2\) also consists of a single convex cycle. %Since \(A_2\) occurs only on the last edge of \(P_1\), we have \(z=z'\). Thus, \(C_1\) and \(C_2\) both contain the terminal edge \(zz_F\), contrary to the definition of a traverse, since the terminal edge belongs only to the last cycle. The same argument shows that \(T_2\) also consists of a single convex cycle, since \(yt\) and the last edge of the \(v_2,z\)-side both have label \(A_1\).

By Remark~\ref{re2.11}, the last edge of $xtPz_F$ has label $A_d$ and the last edge of $ytPz_F$ has label $A_3$. Both are the last edge of $P$, so $A_d=A_3$. This is a contradiction because $d\geq4$ and the labels $A_1,\ldots,A_d$ are pairwise distinct (see Fig.~\ref{fig:lemma31}). Hence, $C$ is a $6$-cycle.
\end{proof}

By Proposition~\ref{P2.5}, every \(6\)-cycle is convex. Suppose that a \(6\)-cycle and a convex cycle with length at least \(8\) share two nonadjacent vertices. Then a geodesic joining these two vertices lies in both cycles, which yields at least two common adjacent edges. Thus, the two cycles intertwine by Proposition~\ref{P2.13}, contradicting Lemma~\ref{L3.1}. Since \(G\) is bipartite, among any three vertices two are nonadjacent. We therefore obtain the following corollary.

\begin{cor}\label{C3.2}
Let \(G\) be a partial cube with \(g(G)=6\). Then a \(6\)-cycle and a convex cycle of length at least \(8\) in \(G\) meet in exactly one edge, or exactly one vertex, or not at all.
\end{cor}

Before proving the intersection properties of a convex cycle with length at least \(8\) with another convex cycle in a partial cube \(G\) with \(g(G)=6\), we need to introduce the notion of a sequence of convex cycle replacements.

\begin{den}\label{def:replacement}
Let \(P\) and \(P'\) be \(u,v\)-geodesics in a partial cube \(G\). A \emph{sequence of convex cycle replacements} from \(P\) to \(P'\) consists of \(u,v\)-paths \(P_0,\ldots,P_m\) and convex cycles \(C_1,\ldots,C_m\), written as
\[
P=P_0\xrightarrow{C_1}P_1\xrightarrow{C_2}\cdots
\xrightarrow{C_m}P_m=P'.
\]
For each \(1\le i\le m\), a half of $C_i$ lies on $P_{i-1}$, i.e., there exist antipodal vertices \(u_i,v_i\) of \(C_i\) where let $N(u_i)\cap V(C_i):=\{w_i,w'_i\}$, %occurring in this order along \(P_{i-1}\) from \(u\) to \(v\), and a cyclic order of \(C_i\) 
such that \(u_iw_iC_iv_i=u_iP_{i-1}v_i\). %Set \(R_i=u_iC_i v_i\), and let \(R_i'\) be the other half of \(C_i\) joining \(u_i\) and \(v_i\), read from \(u_i\) to \(v_i\). 
Denote $R_i:=u_iw_iC_iv_i$ and $R'_i:=u_iw'_iC_iv_i$ The \(i\)-th \emph{cycle replacement} is given by
\[
P_{i-1}=uP_{i-1}u_iR_iv_iP_{i-1}v
\xrightarrow{C_i}
uP_{i-1}u_iR'_iv_iP_{i-1}v=P_i.
\]
In particular, if $C_i$ is convex, the replacement is called {\em convex cycle replacement}. The case \(m=0\) is allowed, in which case \(P=P_0=P'\).
\end{den}

Since subpaths \(R_i\) and \(R_i'\) of \(C_i\) have equal length, each step preserves the endpoints \(u_i\) and \(v_{i}\) and the length. Thus, every \(P_i\) is an \(u,v\)-geodesic. In particular, \(V(R_i')\cap V(P_{i-1})=\{u_i,v_i\}\), since any additional common vertex would occur twice in \(P_i\).

\begin{lem}\label{claim1}
Let \(P\) and \(P'\) be any two distinct geodesics with the same endpoints in a partial cube \(G\). Then there exists a sequence of convex cycle replacements from \(P\) to \(P'\) in \(G\).
\end{lem}

\begin{figure}[htbp]
  \centering
  \includegraphics[width=0.7\linewidth]{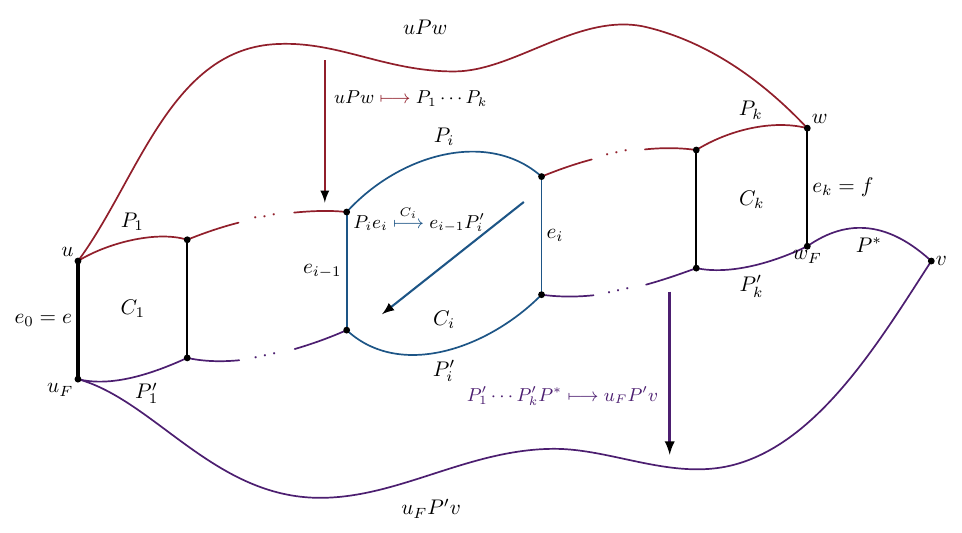}
  \caption{Illustration of the proof of Lemma~\ref{claim1}.}
  \label{fig:lemma35}
\end{figure}

\begin{proof}
Since \(P\) and \(P'\) are geodesics with the same endpoints in a partial cube \(G\), they have the same length. If the length of \(P\) (resp. \(P'\)) is $0$ or $1$, then $P=P'$ and the lemma holds trivially. We now proceed by induction on the length to establish the statement for the case where the length of $P$ (and hence of $P'$) is at least $2$. If the length of \(P\) (resp. \(P'\)) is \(2\) and \(P\ne P'\), then \(P\) and \(P'\) form a \(4\)-cycle \(C\), which is convex in \(G\). The single replacement \(P\xrightarrow{C}P'\) gives the required sequence. Let the common length of \(P\) and \(P'\) be \(n\ge3\) and assume that the assertion holds for any two geodesics with the same endpoints and common length less than \(n\). We proceed to prove the assertion for any two geodesics of length \(n\) with the same endpoints. Let \(u\) and \(v\) be the common endpoints of \(P\) and \(P'\). Read both \(P\) and \(P'\) from \(u\) to \(v\). If their first edges coincide, apply induction to their remaining subpaths and prepend the common edge to each path in the resulting sequence. This completes the proof in this case.

Suppose that their first edges are distinct. Let \(e\) be the first edge of \(P'\), and let \(F\) be the \(\Theta\)-class containing \(e\). Then \(e\) can be written as \(e=uu_F\). By Proposition~\ref{P2.6}, \(P\) contains a unique edge \(f\) in \(F\). Write \(f=ww_F\), where \(w\) is the endpoint of the edge \(f\) closer to the initial vertex \(u\) of \(P\), and let \(P^\ast\) be the \(w_F,v\)-subpath of \(P\). The \(u,w\)-subpath of \(P\) contains no edge belonging to the \(\Theta\)-class \(F\); hence \(u\) and \(w\) lie in the same semicube of \(F\). By Lemma~\ref{L2.9}, choose a convex traverse \(T:=(C_1,\ldots,C_k)\) from \(e=uu_F\) to \(f=ww_F\). Let \(e_0=e,e_1,\ldots,e_k=f\) be its edges in \(F\), in order, so that \(C_i\) contains \(e_{i-1}\) and \(e_i\). Let \(P_i\) and \(P_i'\) be the subpaths of \(C_i\) on the \(u,w\)-side and on the \(u_F,w_F\)-side, respectively, both read from \(e_{i-1}\) toward \(e_i\).

Since \(d(u,w)<d(u,v)\), induction gives a sequence of convex cycle replacements from the \(u,w\)-subpath \(uPw\) of \(P\) to the \(u,w\)-side \(P_1\cdots P_k\) of \(T\). Appending \(e_kP^\ast\) to each path in this sequence gives a sequence of convex cycle replacements from \(P\) to \(P_1\cdots P_k e_kP^\ast\). Each extended walk has length \(d(u,v)\) and is therefore an \(u,v\)-geodesic. For \(0\le i\le k\), put
\[
P^{(i)}=P_1\cdots P_i\,e_i\,P_{i+1}'\cdots P_k'P^\ast,
\]
with empty blocks omitted. Thus, the geodesic just obtained is \(P^{(k)}\).

For \(i=k,k-1,\ldots,1\), the edges \(e_{i-1}\) and \(e_i\) are antipodal on \(C_i\). Hence, \(P_i e_i\) and \(e_{i-1}P_i'\) are the two halves of \(C_i\) with the same ordered endpoints. Replacing \(P_i e_i\) in \(P^{(i)}\) by \(e_{i-1}P_i'\) gives \(P^{(i-1)}\). Thus, a sequence of convex cycle replacements from \(P^{(k)}\) to \(P^{(0)}\) is given by
\[
P^{(k)}\xrightarrow{C_k}P^{(k-1)}\xrightarrow{C_{k-1}}\cdots
\xrightarrow{C_1}P^{(0)},
\]
and \(P^{(0)}=e_0P_1'\cdots P_k'P^\ast\). Since \(P^{(0)}\) and \(P'\) share the same first edge \(e_0=e\), applying the induction hypothesis to their remaining subpaths \(P_{1}'\cdots P_{k}'P^\ast\) and \(u_{F}P'v\) with \(e_0\) fixed completes the desired sequence of convex cycle replacements from \(P\) to \(P'\) (see Fig.~\ref{fig:lemma35}).
\end{proof}

\begin{lem}\label{claim2}
Let \(G\) be a partial cube with \(g(G)=6\), and let \(e\) and \(e'\) be distinct edges in a \(\Theta\)-class \(F\) of \(G\). Suppose that \(P\) is a side of a convex traverse \(T\) from \(e\) to \(e'\) and that \(P\xrightarrow{C}P'\) is a convex cycle replacement, where \(C\) is a \(6\)-cycle. Then \(P'\) is a same side of a convex traverse \(T'\) from \(e\) to \(e'\).
\end{lem}

\begin{proof}
Let \(G\) be a partial cube with \(g(G)=6\). Write \(T:=(C_1,\ldots,C_k)\), \(e=uu_F\), and \(e'=vv_F\), where \(P\) is the \(u,v\)-side of \(T\). Then \(P\) is \(u,v\)-geodesics in \(W_{uu_F}\). Let \(e_{i}\in F\) ($1\le i\le k-1$) be the common edge of \(C_i\) and \(C_{i+1}\), and $e_0:=e$, $e_k:=e'$. For \(1\le i\le k\), let \(P_i\) be the subpath of $P$ in \(C_i\), read from its endpoint on \(e_{i-1}\) to its endpoint on \(e_i\). Then, \(P=P_1\cdots P_k\), and \(|E(P_i)|=|E(C_i)|/2-1\ge 2\) by Remark~\ref{re2.11}.

Let \(P_C=v_0v_1v_2v_3\) be the half of \(C\) on \(P\), and let \(P_C'=v_0v_1'v_2'v_3\) be the half that replaces it. Every label of edges of \(C\) occurs on \(P_C\) by Remark~\ref{re2.11}. Since \(P_C\) lies in \(W_{uu_F}\), the cycle \(C\) contains no edge in \(F\) and is therefore distinct from every \(C_i\). If \(P_C\) has edges on \(P_{t_1},P_{t_2},P_{t_3}\) with \(1\le t_1<t_2<t_3\le k\), then \(P_{t_2}\) would be a subpath of \(P_C\). Since \(P_C\) has length \(3\) and contains an edge from each of \(P_{t_1}\) and \(P_{t_3}\), we would have \(|E(P_{t_2})|=1\), contrary to \(|E(P_{t_2})|\ge 2\). If all three edges of \(P_C\) lay on some \(P_i\), then \(C_i\) would have length at least \(8\) and share three edges with \(C\), contrary to Corollary~\ref{C3.2}. Thus, the edges of \(P_C\) lie on exactly two consecutive subpaths \(P_t\) and \(P_{t+1}\) for \(1\le t\le k-1\). By reversing \(T\), \(P\), and \(P'\) if necessary and relabeling accordingly, we may assume that \(v_0v_1v_2\) lies on \(P_t\) and \(v_2v_3\) is the first edge of \(P_{t+1}\). Since \(C\) and \(C_t\) share the edges \(v_0v_1\) and \(v_1v_2\), Corollary~\ref{C3.2} implies that \(C_t\) is a \(6\)-cycle. Hence, \(P_t=v_0v_1v_2\), \(e_{t-1}=v_0(v_0)_F\), and \(e_t=v_2(v_2)_F\).

Let \(A,B,D\) be the labels of \(v_0v_1,v_1v_2,v_2v_3\), respectively. Let \(z\) be the antipode of \(v_1\) on \(C_t\), so that \(C_t=v_0v_1v_2(v_2)_Fz(v_0)_Fv_0\). Since \(v_2'\) is the antipode of \(v_1\) on \(C\), we have
\[
S(z,v_2')
=S(z,v_1)\mathbin{\triangle}S(v_1,v_2')
=\{A,B,F\}\mathbin{\triangle}\{A,B,D\}
=\{F,D\}.
\]
If \(z_F\) existed, then \(d(z_F,v_0)=d(z,(v_0)_F)=1\), so \(zz_Fv_0(v_0)_Fz\) would be a \(4\)-cycle, contrary to \(g(G)=6\). Thus, every \(z,v_2'\)-geodesic starts with an edge labeled \(D\), followed by an edge labeled \(F\). In particular, \((v_2')_F\) exists and is adjacent to \(z\). The paths \(v_2v_3v_2'\) and \((v_2)_Fz(v_2')_F\) lie in \(W_{v_2(v_2)_F}\) and \(W_{(v_2)_F v_2}\), respectively. Moreover, \(v_{3}z\notin E(G)\). Hence, \(v_2(v_2)_Fz(v_2')_Fv_2'v_3v_2\) is a \(6\)-cycle. It shares \(e_t=v_2(v_2)_F\) and \(v_2v_3\) with \(C_{t+1}\), so \(C_{t+1}\) is also a \(6\)-cycle by Corollary~\ref{C3.2}.

Write \(P_{t+1}=v_2v_3v_4\), so \(e_{t+1}=v_4(v_4)_F\). Set \(P_t'=v_0v_1'v_2'\) and \(P_{t+1}'=v_2'v_3v_4\). By Remark~\ref{re2.11}, the labels on \(P_t'P_{t+1}'\) occur in the order \(D,B,A,H\), where \(H\) is the label of \(v_3v_4\). Since \(P_{t+1}'\) is a subpath of \(P'\), we have \(d\bigl((v_2')_F,(v_4)_F\bigr)=d(v_2',v_4)=2.\) Let \(z'\) be the internal vertex of a geodesic between \((v_2')_F\) and \((v_4)_F\). Thus, the geodesic \((v_{2}')_{F}z'(v_4)_{F}\) lies in \(W_{u_Fu}\). The geodesic \(P_{t+1}'=v_2'v_3v_4\) lies in \(W_{uu_F}\), and \(v_2'(v_2')_F\) and \(v_4(v_4)_F\) are edges in \(F\). The six vertices \(v_0,v_1',v_2',(v_2')_F,z\), and \((v_0)_F\) form the \(6\)-cycle \(C_t'=v_0v_1'v_2'(v_2')_Fz(v_0)_Fv_0\). Similarly, the six vertices \(v_2',v_3,v_4,(v_4)_F,z'\), and \((v_2')_F\) form the \(6\)-cycle \(C_{t+1}'=v_2'v_3v_4(v_4)_Fz'(v_2')_Fv_2'\). Since \(g(G)=6\), both \(C_t'\) and \(C_{t+1}'\) are shortest cycles of \(G\) and hence convex by Proposition~\ref{P2.5}.

\begin{figure}[htbp]
  \centering
  \includegraphics[width=0.8\linewidth]{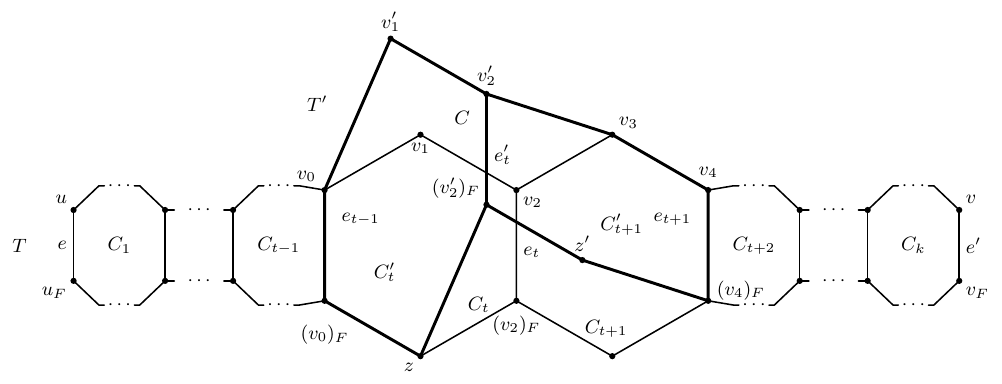}
  \caption{Illustration of the replacement of \(T\) by \(T'\).}
  \label{fig:lemma36}
\end{figure}

Put \(C_i'=C_i\) and \(P_i'=P_i\) for \(i\notin\{t,t+1\}\). Set \(T':=(C'_1,\ldots,C'_k)\), \(P'=P_1'\cdots P_k'\), and \(e_i'=e_i\) for \(i\ne t\) with \(e_t'=v_2'(v_2')_F\). The edges \(e'_0, \ldots, e'_k\) are distinct, and \(e'_{i-1}\) and \(e'_i\) are the only edges of \(C'_i\) in \(F\). By Remark~\ref{re2.11}, they are antipodal in \(C'_i\), and \(\mathcal{L}(P_i') = \mathcal{L}(C_i') \setminus \{F\}\). Since \(P'\) is a geodesic, the label sets \(\mathcal{L}(P_i')\) are pairwise disjoint, implying \(\mathcal{L}(C_i') \cap \mathcal{L}(C_j') = \{F\}\) for all \(i \ne j\). For \(1\le i<k\), convexity and the fact that \(F\) is a matching imply \(C_i' \cap C_{i+1}'\) consists exactly of \(e_i'\) and its endpoints. By the construction, \(P\xrightarrow{C}P'\), so $P'$ is also a $u,v$-geodesic in $G$.
%For \(j\ge i+2\), pick \(xy \in P_{i+1}'\). Since \(P'\) crosses \(F_{xy}\) only at \(xy\), \(P_i' \subseteq W_{xy}\) and \(P_j' \subseteq W_{yx}\). As \(F_{xy} \ne F\) and \(F_{xy}\) occurs on \(C_{i+1}'\), neither \(C_i'\) nor \(C_j'\) contains an edge of \(F_{xy}\); by connectedness, \(C_i' \subseteq W_{xy}\) and \(C_j' \subseteq W_{yx}\), so \(C_i' \cap C_j' = \emptyset\). Finally, the part of \(\bigcup_{i=1}^k C_i'\) in \(W_{uu_F}\) is precisely \(P'\), and its parts in \(W_{u_Fu}\) concatenate to a path \(Q'\). Since the edges labeled \(F\) on each \(C_i'\) are antipodal, \(|E(Q')| = |E(P')| = d(u,v) = d(u_F,v_F)\). Thus, \(P'\) and \(Q'\) are geodesics. 
Since every \(C_i'\) is convex, \(T'\) is a convex traverse from \(e\) to \(e'\) by Definition~\ref{D2.8}.
\end{proof}

In what follows, we study the intersection of a convex cycle of length at least 8 with another convex cycle in a partial cube of girth \(6\).

\begin{lem}\label{lem3.3}
Let \(G\) be a partial cube with \(g(G)=6\). If \(C\) and \(C'\) are distinct convex cycles in \(G\) and \(|E(C)|\ge8\), then \(C\cap C'\) is empty, a single vertex, or a single edge together with its endpoints.
\end{lem}

\begin{proof}
The intersection of two convex subgraphs is connected whenever it is nonempty. Suppose to the contrary that two distinct convex cycles in \(G\) share at least two edges and that one of them has length at least \(8\). By Corollary~\ref{C3.2}, both cycles have length at least \(8\). By Proposition~\ref{P2.13}, they intertwine. Among all intertwining pairs of convex cycles in \(G\) in which both cycles have length at least \(8\), choose a pair \(C,C'\) with minimum residue of intertwining. Write \(C=v_0v_1\cdots v_{2m+2n_1-1}v_0\) and \(C'=u_0u_1\cdots u_{2m+2n_2-1}u_0,\) where \(u_i=v_i\) for \(0\le i\le m\) and \(m\ge2\), so that \(v_0v_1\cdots v_m\) is their common path. This path is shorter than half of either cycle by Lemma~\ref{lem2.14}. Hence, \(n_1,n_2\ge1\) and \(i(C,C')=n_1+n_2\).

Let \(F\) and \(H\) be the labels of \(v_{m-2}v_{m-1}\) and \(v_{m-1}v_m\), respectively. The antipodes of \(v_{m-1}=u_{m-1}\) on \(C\) and \(C'\) are \(z=v_{2m+n_1-1}\) and \(z'=u_{2m+n_2-1}\), respectively. By Proposition~\ref{P2.3}, the edges \(zz_F\) and \(zz_H\) lie on \(C\), and the edges \(z'z_F'\) and \(z'z_H'\) lie on \(C'\). Each of \(F\) and \(H\) separates \(v_{m-1}\) from both \(z\) and \(z'\), since each occurs on a half of \(C\) joining \(v_{m-1}\) to \(z\) and on a half of \(C'\) joining \(u_{m-1}\) to \(z'\). Thus, \(F,H\notin S(z,z')\).

In the cyclic orders given above, \(z_H=v_{2m+n_1}\) and \(z_H'=u_{2m+n_2}\). The subpaths from \(z_H\) to \(v_0\) on \(C\) and from \(z_H'\) to \(u_0\) on \(C'\), read in these orders, have lengths \(n_1\) and \(n_2\), respectively. Since \(v_0=u_0\) and \(S(z_H,z_H')=S(z,z')\), we obtain
\[
n:=d(z,z')=d(z_H,z_H')\le n_1+n_2=i(C,C').
\]

By Lemma~\ref{L2.9}, choose convex traverses \(T\) from \(zz_F\) to \(z'z_F'\) and \(T'\) from \(zz_H\) to \(z'z_H'\), respectively. Let \(P\) and \(P'\) be their respective \(z,z'\)-sides. By Lemma~\ref{claim1}, choose a sequence of convex cycle replacements
\[
P=P_0\xrightarrow{C_1^\ast}P_1\xrightarrow{C_2^\ast}\cdots
\xrightarrow{C_k^\ast}P_k=P',
\]
taking the empty sequence if \(P=P'\). Every \(P_j\) is a \(z,z'\)-geodesic, so it contains no edge in \(F\) or \(H\). By Remark~\ref{re2.11}, every label of \(C_j^\ast\) occurs on its half on \(P_{j-1}\). Thus, \(C_j^\ast\) also contains no edge in \(F\) or \(H\).

Suppose that \(C_t^\ast\) for \(1\le t\le k\) is the first replacement cycle of length at least \(8\). Let \(P^\ast\) be its half on \(P_{t-1}\) and set \(h=|E(P^\ast)|\ge 4\). All earlier replacements use \(6\)-cycles, so repeated application of Lemma~\ref{claim2} shows that \(P_{t-1}\) is the \(z,z'\)-side of a convex traverse \(T_1:=(C_1,\ldots,C_r)\) from \(zz_F\) to \(z'z_F'\). Write \(P_{t-1}=P^{(1)}\cdots P^{(r)}\), where \(P^{(i)}\) is the subpath of \(C_i\) on \(P_{t-1}\). By Remark~\ref{re2.11}, \(|E(P^{(i)})|=|E(C_i)|/2-1\ge 2\).

%\begin{figure}[htbp]
%  \centering
  %\includegraphics[width=0.4\linewidth]{replace8.pdf}
 % \caption{The replacement cycle \(C_t^\ast\) and the traverses in \(F\) and \(H\).}
 % \label{fig:replace8}
%\end{figure}

If $P^\ast$ shares edges with three or more of the subpaths $P^{(i)}$, then among those $P^{(i)}$ that lie strictly between the first and last such subpaths, at least one is fully contained in $P^\ast$. Select any such subpath and denote it by $P^{(i_1)}$. Otherwise---if $P^\ast$ shares edges with at most two of the $P^{(i)}$---then, since $P^\ast$ contains exactly $h$ edges, at least one of those two subpaths must contain at least two edges of $P^\ast$. Choose an index $i_1$ such that $ \left|E(P^\ast) \cap E(P^{(i_1)})\right| \geq 2$. In both cases, set $s := \left|E(P^\ast) \cap E(P^{(i_1)})\right|$ and therefore $s\geq 2$. The cycles \(C_{i_1}\) and \(C_t^\ast\) are distinct because \(C_{i_1}\) contains edges in \(F\) and \(C_t^\ast\) contains no edge in \(F\). They intertwine by Proposition~\ref{P2.13}, and Corollary~\ref{C3.2} implies that \(C_i\) has length at least \(8\). Their common path has length at least \(s\). Since \(P^\ast\) and \(P^{(i_1)}\) are subpaths of \(P_{t-1}\), we have \(|E(P^\ast)\cup E(P^{(i_1)})|=h+|E(P^{(i_1)})|-s\le n.\) Therefore,
\[
\begin{aligned}
i(C_{i_1},C_t^\ast)=h+|E(P^{(i_1)})|+1-2s\le |E(P^\ast)\cup E(P^{(i_1)})|+1-s\le n-1<i(C,C').
\end{aligned}
\]
This contradicts the choice of \(C,C'\), since both cycles in the new pair have length at least \(8\). Hence, every replacement uses a \(6\)-cycle. Applying Lemma~\ref{claim2} successively shows that \(P'\) is the \(z,z'\)-side of a convex traverse \(T_2\) from \(zz_F\) to \(z'z_F'\), with \(T_2=T\) if \(k=0\).

Let \(C_F\) and \(C_H\) be the first cycles of \(T_2\) and \(T'\), respectively. The edge \(zz_F\) lies on \(C_F\). By Remark~\ref{re2.11}, every label of \(C_H\) other than \(H\) occurs on \(P'\), so \(C_H\) contains no edge in \(F\). Thus, \(C_F\) and \(C_H\) are distinct. Their subpaths on \(P'\) both start at \(z\) and have length at least \(2\), so the two cycles intertwine by Proposition~\ref{P2.13}.

Suppose that one of \(C_F\) and \(C_H\) has length at least \(8\). Then both do by Corollary~\ref{C3.2}. Let \(\ell_F\) and \(\ell_H\) be the lengths of their respective subpaths on \(P'\). Their common path has length at least \(\min\{\ell_F,\ell_H\}\), and \(3\le \ell_F,\ell_H\le n\). Thus, we have \(|\ell_F-\ell_H|\le n-3\). Therefore,
\[
i(C_F,C_H)
\le (\ell_F+1)+(\ell_H+1)-2\min\{\ell_F,\ell_H\}
=|\ell_F-\ell_H|+2\le n-1<i(C,C').
\]
This again contradicts the choice of \(C,C'\). Thus, \(C_F\) and \(C_H\) are both \(6\)-cycles.

Let \(zxy\) be the initial \(2\)-path of \(P'\), and let \(A\) and \(B\) be the labels of \(zx\) and \(xy\), respectively. Let \(u\) be the neighbor of \(z_F\) on \(C_F\) other than \(z\), and let \(v\) be the neighbor of \(z_H\) on \(C_H\) other than \(z\). By Remark~\ref{re2.11}, \(z_Fu\) and \(z_Hv\) both have label \(B\). Hence, \(S(z,u)=\{F,B\}\), \(S(z,v)=\{H,B\}\), and \(S(u,v)=\{F,H\}\). If a \((u,v)\)-geodesic starts with an edge labeled \(F\), then its internal vertex \(w\) satisfies \(S(z,w)=\{B\}\) and \(S(y,w)=\{A\}.\) Thus, \(w\) is adjacent to \(z\) and \(y\).  %Since \(S(z,x)=\{A\}\) and \(A\ne B\), we have \(w\ne x\). 
This gives the \(4\)-cycle \(zxywz\).

\begin{figure}[htbp]
  \centering
  \includegraphics[width=.4\linewidth]{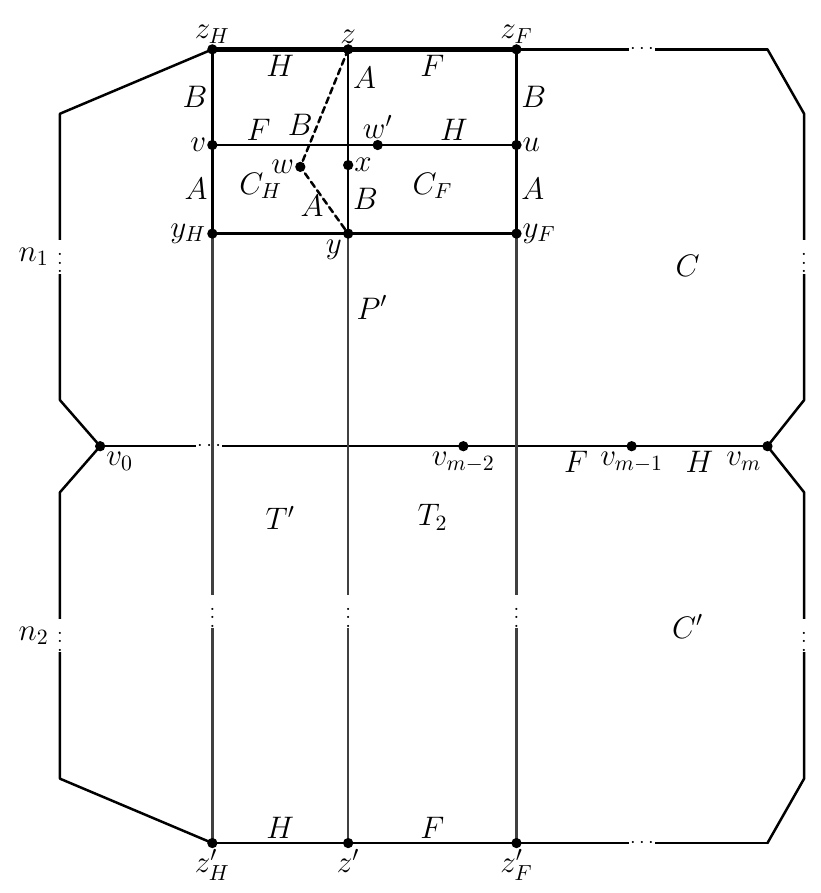}
  \caption{The first cycles \(C_F\) and \(C_H\) share the path \(zxy\).}
  \label{fig:1cycles}
\end{figure}

It follows that every \(u,v\)-geodesic starts with an edge labeled \(H\), followed by an edge labeled \(F\). Let \(w'\) be the internal vertex of one such geodesic. Then \(S(z,w')=S(z,u)\mathbin{\triangle}\{H\}=\{F,B,H\}\). The sets \(S(z,a)\) for \(a=z,z_F,u,w',v,z_H\) are \(\emptyset,\{F\},\{F,B\},\{F,B,H\},\{H,B\},\\\{H\}\), respectively. Since \(F,H,B\) are pairwise distinct, these six vertices are pairwise distinct. Thus, \(zz_Fuw'vz_Hz\) is a \(6\)-cycle (see Fig.~\ref{fig:1cycles}). It shares the two edges \(zz_F\) and \(zz_H\) with \(C\), contrary to Corollary~\ref{C3.2}.
\end{proof}

Next, we use regularity and finiteness to prove that every 3-path in a finite regular partial cube \(G\) with \(g(G)=6\) lies in a unique convex cycle of \(G\).

\begin{lem}\label{lem3.4}
Let \(G\) be a finite \(k\)-regular partial cube with \(g(G)=6\) for \(k\ge2\). Then every \(3\)-path in \(G\) is contained in a unique convex cycle of \(G\).
\end{lem}

\begin{proof}
We first prove that, in a finite \(k\)-regular partial cube \(G\) with \(g(G)=6\) for \(k\ge2\), every \(3\)-path is contained in at most one convex cycle of \(G\). Suppose to the contrary that a \(3\)-path \(v_0v_1v_2v_3\) is contained in two distinct convex cycles \(C\) and \(C'\) in \(G\). Since they share three edges, Lemma~\ref{lem3.3} implies that both have length \(6\). Write \(C=v_0v_1v_2v_3v_4v_5v_0\), and \(C'=v_0v_1v_2v_3v_4'v_5'v_0\).  Since \(C'\) is convex and contains the antipodal vertices \(v_0\) and \(v_3\) of \(C\), Lemma~\ref{lem2.14} gives \(C\subseteq C'\), and hence \(C=C'\). This is a contradiction.

In the following, we prove that every \(3\)-path in \(G\) is contained in at least one convex cycle of \(G\). Suppose to the contrary that a \(3\)-path \(xuvw\) is contained in no convex cycle. Let \(\mathcal C\) be the family of convex cycles containing \(uvw\), and put \(m=|\mathcal C|\) (in particular, \(\mathcal C\) may be empty---equivalently, the $2$-path $uvw$ is not contained in any convex cycle). Let \(E_u=\{ua\in E(G)\mid a\ne v\}\) and \(E_w=\{wb\in E(G)\mid b\ne v\}\). Since \(G\) is triangle-free, \(uw\notin E(G)\). Thus, each \(ua\in E_u\) extends \(uvw\) to the \(3\)-path \(auvw\), and each \(wb\in E_w\) extends \(uvw\) to the \(3\)-path \(uvwb\). For \(C\in\mathcal C\), let \(e_u(C)\) be the edge of \(C\) incident with \(u\) other than \(uv\) and \(e_w(C)\) the edge of \(C\) incident with \(w\) other than \(wv\). Put \(E_u(\mathcal C)=\{e_u(C)\mid C\in\mathcal C\}\) and \(E_w(\mathcal C)=\{e_w(C)\mid C\in\mathcal C\}\).

\begin{claim}\label{claim:bijection}
The maps \(C\mapsto e_u(C)\) and \(C\mapsto e_w(C)\) are bijections from \(\mathcal C\) onto \(E_u(\mathcal C)\) and \(E_w(\mathcal C)\), respectively.
\end{claim}

\begin{proof}
Let \(C,C'\in\mathcal C\). If \(e_u(C)=e_u(C')=ua\), then both cycles contain the \(3\)-path \(auvw\). Similarly, if \(e_w(C)=e_w(C')=wb\), then both contain the \(3\)-path \(uvwb\). Since a \(3\)-path is contained in at most one convex cycle, either equality implies \(C=C'\). Thus, both maps are injective. By definition, every edge in \(E_u(\mathcal C)\) has the form \(e_u(C)\) for some \(C\in\mathcal C\), and every edge in \(E_w(\mathcal C)\) has the form \(e_w(C)\) for some \(C\in\mathcal C\). Thus, both maps are surjective.
\end{proof}

 Applying the preceding construction to the \(2\)-path \(uvw\), \(ux\in E_u\setminus E_u(\mathcal C)\). By \(k\)-regularity and Claim~\ref{claim:bijection},
\[
|E_w\setminus E_w(\mathcal C)|
=k-1-m
=|E_u\setminus E_u(\mathcal C)|\ge 1.
\]
Choose \(wy\in E_w\setminus E_w(\mathcal C)\). Any convex cycle containing \(uvwy\) would belong to \(\mathcal C\) and have \(e_w(C)=wy\), contrary to the choice of \(wy\). Thus, \(uvwy\) is a \(3\)-path contained in no convex cycle. Repeating this argument with the last \(3\)-path at each step gives walks of arbitrary length in which every three consecutive edges form a \(3\)-path contained in no convex cycle.

Because \(G\) is finite, its diameter \(\operatorname{diam}(G)\) is finite. Hence, we may choose such a walk \(W=u_0u_1\cdots u_N\) with \(N>\operatorname{diam}(G)\) and let \(e_i=u_{i-1}u_i\) for \(1\le i\le N\). Since a walk with pairwise distinct labels is a geodesic, some label occurs twice on \(W\). Let \(j\) be the first index for which \(e_j\) has the same label as an earlier edge \(e_i\). The index \(i\) is unique because the labels of \(e_1,\ldots,e_{j-1}\) are pairwise distinct. Denote the common label by \(F\). The prefix \(u_0\cdots u_{j-1}\) is a geodesic, so its only edge incident with \(u_{j-1}\) is \(e_{j-1}\). By construction of \(W\), \(e_j\ne e_{j-1}\), and hence \(e_i\ne e_j\).

Put \(P=u_i\cdots u_{j-1}\). As a subpath of \(u_0\cdots u_{j-1}\), it is a geodesic. The geodesic \(P\) contains no edge in \(F\), so its endpoints \(u_i\) and \(u_{j-1}\) lie in the same semicube of \(F\). Apply Lemma~\ref{L2.11} to \(P\) and the edges \(u_iu_{i-1}\) and \(u_{j-1}u_j\). If \(P\) contains a half \(u_a\cdots u_b\) of a convex cycle \(C\), then \(b-a=|E(C)|/2\ge 3\), so the \(3\)-path \(u_au_{a+1}u_{a+2}u_{a+3}\) lies on \(C\). If \(P\) is the \(u_i,u_{j-1}\)-side of a convex traverse \(T:=(C_1,\ldots,C_t)\) from \(e_i\) to \(e_j\), then its initial subpath on \(C_1\) has length \(|E(C_1)|/2-1\ge 2\) by Remark~\ref{re2.11}. Together with \(e_i\), the first two edges of \(P\) give the \(3\)-path \(u_{i-1}u_iu_{i+1}u_{i+2}\) on \(C_1\). In either case, three consecutive edges of \(W\) lie on a convex cycle, contrary to the construction of \(W\). Therefore, every \(3\)-path is contained in a convex cycle, and the first part of the proof gives uniqueness.
\end{proof}

\begin{thm}\label{thm3.5}
Let \(G\) be a finite \(k\)-regular partial cube of girth \(6\), where \(k\geq2\). Then every convex cycle in \(G\) has length \(6\).
\end{thm}

\begin{proof}
If \(k=2\), then connectedness together with girth \(g(G)=6\) implies that \(G\cong C_6\). Suppose now that \(k\ge3\) and that a convex cycle \(C\) has length at least \(8\). Take a \(2\)-path \(uvw\) on \(C\). Since \(C\) is induced and the degree of \(w\) in \(G\) is \(k\ge3\), \(w\) has a neighbor \(x\notin V(C)\). By Lemma~\ref{lem3.4}, the path \(uvwx\) lies on a convex cycle distinct from \(C\) that shares \(uv\) and \(vw\) with \(C\). This contradicts Lemma~\ref{lem3.3}.
\end{proof}

We now prove our main theorem.

\begin{proof}[\textbf{Proof of Theorem~\ref{thm1.3}}]
Let $G$ be a finite $k$-regular partial cube of girth $6$. By Theorem~\ref{thm3.5}, every convex cycle in $G$ has length $6$. The implication \textup{(a)}$\Rightarrow$\textup{(c)} in Theorem~\ref{thm1.2} gives $G\cong M_{2k-1}$. Conversely, $M_{2k-1}$ is a finite $k$-regular partial cube of girth $6$ for every $k\geq2$.
\end{proof}

\section{Concluding remarks}
In this paper, we proved that the finite regular partial cubes of girth \(6\) are precisely the middle-level graphs. Since vertex-transitivity implies regularity, this settles Marc's conjecture (Conjecture~\ref{C1.1}). Together with Marc's earlier result \cite[Corollary~2.11]{mar16}, Theorem~\ref{thm1.3} shows that the finite regular partial cubes of girth greater than \(4\) are precisely \(K_1\), \(K_2\), the even cycles \(C_{2n}\) for \(n\geq 4\), and the middle-level graphs \(M_{2k+1}\) for \(k\geq 1\), where acyclic graphs are taken to have infinite girth. Since partial cubes are bipartite, girth \(4\) is the only remaining case.

A graph is \emph{prime} with respect to a given graph product if it is nontrivial and cannot be represented as the product of two nontrivial graphs. For the Cartesian product, this means that a nontrivial graph \(G\) is prime if \(G = G_1 \,\square\, G_2\) implies that \(G_1\) or \(G_2\) is \(K_1\) \cite{hik11}. If a finite regular partial cube \(G\) can be written as \(H\square K\), then both \(H\) and \(K\) are partial cubes \cite{o08}. They are also regular, since \(\deg_G(h,k)=\deg_H(h)+\deg_K(k)\) for every \((h,k)\in V(G)\) \cite{hik11}. By the Cartesian prime factorization theorem~\cite[Theorem~6.6]{hik11}, every finite regular partial cube with at least two vertices therefore admits a unique factorization into Cartesian prime regular partial cubes.

The Cartesian product of two finite regular partial cubes is again a finite regular partial cube. If both factors have at least two vertices, one edge from each factor gives a \(4\)-cycle in the product~\cite[Lemma~6.3]{hik11}. Thus, the product has girth \(4\). For example, \(K_2\square M_{2k+1}\) is \((k+2)\)-regular and has girth \(4\) for every \(k\geq1\). It follows that every finite regular partial cube with at least two vertices and girth greater than \(4\) is Cartesian prime. Together with the unique factorization, this reduces the remaining classification to the finite Cartesian prime regular partial cubes of girth \(4\).

In the cubic case, if \(G=H\square K\) and both factors have at least two vertices, their degrees are \(1\) and \(2\), in some order. Hence, one factor is \(K_2\) and the other is an even cycle \(C_{2n}\) with \(n\geq2\). Thus, the finite cubic partial cubes that admit a nontrivial Cartesian factorization are precisely the even prisms \(K_2\square C_{2n}\) with \(n\geq2\). Bre\v{s}ar et al.~\cite{bklm04} used cubic inflation to construct Cartesian prime cubic partial cubes. Eppstein~\cite{epp06} obtained infinite families from simplicial arrangements of lines and pseudolines. Klav\v{z}ar and Shpectorov~\cite{ks07} used cubic expansions and contractions to relate known examples and construct new ones. In Marc's classification of finite cubic vertex-transitive partial cubes~\cite[Theorem~1.1]{mar171}, the Cartesian prime graphs of girth \(4\) are the cubic permutahedron, the truncated cuboctahedron, and the truncated icosidodecahedron.

The known Cartesian prime cubic partial cubes of girth \(4\) include several infinite families and many sporadic examples. It seems very challenging to completely list cubic partial cubes of girth \(4\), which motivates a structural characterization of the finite Cartesian prime cubic partial cubes of girth \(4\).

\begin{problem}\label{prob:girth4}
Characterize the finite Cartesian prime cubic partial cubes of girth \(4\).
\end{problem}

\end{document}